\documentclass[11pt]{amsart}
\usepackage[a4paper,hmargin=0.975in,top=0.99in,bottom=1.17in]{geometry}
\usepackage[utf8]{inputenc}
\usepackage[T1]{fontenc}
\usepackage{lmodern}
\usepackage{amsmath,amssymb,amsthm,mathtools}
\usepackage{enumitem}
\usepackage[colorlinks=true,linkcolor=blue,citecolor=blue,urlcolor=blue]{hyperref}
\setlist{itemsep=0pt,topsep=2pt}
\theoremstyle{plain}
\numberwithin{equation}{section}
\newtheorem{theorem}[equation]{Theorem}
\newtheorem{proposition}[equation]{Proposition}
\newtheorem{lemma}[equation]{Lemma}

\newtheorem{mainthm}{Theorem}

\newtheorem{maincor}[mainthm]{Corollary}

\theoremstyle{definition}
\newtheorem{definition}[equation]{Definition}
\newtheorem{remark}[equation]{Remark}

\newcommand{\QQ}{\mathbb{Q}}
\newcommand{\ZZ}{\mathbb{Z}}
\newcommand{\RR}{\mathbb{R}}
\newcommand{\CC}{\mathbb{C}}
\newcommand{\Qbar}{\overline{\mathbb{Q}}}
\newcommand{\Kbar}{\overline{K}}
\newcommand{\hh}{\hat{h}}
\newcommand{\cO}{\mathcal{O}}
\newcommand{\eu}{\mathrm{e}}
\DeclareMathOperator{\rk}{rk}
\DeclareMathOperator{\Lie}{Lie}
\DeclareMathOperator{\codim}{codim}
\DeclareMathOperator{\Supp}{Supp}
\newcommand{\Nm}{\mathrm N}

\begin{document}

\title[On effective integral points in abelian varieties]{On effective integral points in abelian varieties minus several ample divisors}
\author{Jorge B. Mello }
\address{Department of Mathematics and Statistics, Oakland University, Auburn Hills, MI, USA}
\email{jorgedemellojr@oakland.edu}
\date{}

\begin{abstract}
Let $A$ be an abelian variety of dimension $g$ over a number field $K$, and let $D_1,\dots,D_n$ be ample effective divisors on $A$ over $K$, any $g$ of which meet in a finite set. We prove that if $S$ is a finite set of places of $K$ with $n>(g-1)|S|$, then the N\'eron--Tate height of the $S$-integral points of $A\smallsetminus(D_1\cup\dots\cup D_n)$ is bounded by an explicit expression in effectively computable constants. The proof combines Runge's method with lower bounds for linear forms in abelian logarithms and generalizes the work of Bosser and Surroca for $g=1$. We show that the same holds on a subvarieties of $A$, with its dimension in place of $g$. For instance, this implies that the $S$-integral points of degree at most two on a non-hyperelliptic curve of genus at least three minus $n>|S|$ rational points have height bounded effectively in terms of a basis of the Mordell--Weil group of the Jacobian.
\end{abstract}

\maketitle

\section{Introduction}

A famous theorem of Siegel \cite{Si29} states that an affine curve of genus at least one, or of genus zero with at least three points at infinity, has finitely many integral points. His proof is not effective. Baker's theory of linear forms in logarithms made this effective for large classes of curves \cite{BC70,Bi95}. For elliptic curves, Lang \cite{La78} suggested the use of elliptic logarithms. In fact, an integral point of large height lies close, at some place, to the origin, and a lower bound for a linear form in elliptic logarithms then bounds its height. With David's explicit lower bounds \cite{Da95} this became a practical method \cite{ST94,GPZ94}, and Bosser and Surroca \cite{BS13}, see also \cite{BS14,Su07}, carried it out over number fields, explicitly in terms of $S$, the degree and the Mordell--Weil group. Recently, Harrison \cite{Ha26} obtained effective bounds of this kind for curves of genus at least one with two rational points at infinity, over $\QQ$ or an imaginary quadratic field, using heights and o-minimality.

In higher dimension, Faltings \cite{Fal91} proved that an abelian variety minus an ample divisor has finitely many integral points, and Vojta \cite{Vo96,Vo99} extended this to semiabelian varieties. Neither proof is effective. Runge's method \cite{Ru87} is effective when the divisor at infinity has many components. It was developed in all dimensions by Levin \cite{Le08} and Le Fourn \cite{LF19}, and combined with Baker's inequality for the multiplicative group by Levin \cite{Le14}. Habegger \cite{Hab17} related it to the quasi-equivalence of heights. On an abelian variety of dimension $g$, it implies effective bounds when $n>g|S|$, for divisors $D_1,\dots,D_n$ any $g+1$ of which have empty intersection \cite{Le08}. To our knowledge, no effective result beyond this condition was known for $g\ge2$.

In this paper we combine Runge's method with lower bounds for linear forms in abelian logarithms. When $g\ge2$, the divisors at infinity are no longer finite, and linear forms in logarithms say nothing about how close a point can come to a hypersurface. They do control the distance to a single algebraic point. In fact, we show that at every place a rational point $P$ of large height lies at distance at least $\exp(-c(\log\hh(P))^\kappa)$ from a fixed algebraic point. The two ideas meet at the intersections of the components. We show that a point that is $v$-adically close to $g$ of them is close to their intersection, which is finite, and there the bound above applies. Hence at each place at most $g-1$ components come close to the point, and if $n>(g-1)|S|$, one of them stays away from it at every place of $S$, and Runge's argument bounds its height.

Throughout, $K$ is a number field with set of places $M_K$. For $v\in M_K$ we put $n_v=[K_v:\QQ_v]/[K:\QQ]$, normalise $|\cdot|_v$ so that it extends the usual absolute value of $\QQ$, and fix an extension of $v$ to $\Kbar$. Let $A/K$ be an abelian variety of dimension $g\ge1$, $L$ a symmetric ample line bundle on $A$ and $\hh$ the N\'eron--Tate height attached to $L$. For an effective divisor $D$ on $A$ we fix Weil functions $\lambda_{D,v}$, given by local equations of $D$ in a fixed projective embedding of $A$ (\S\ref{sec:weil}).

We say that a family $(c_v)_{v\in M_K}$ of real numbers is an \emph{$M_K$-constant} if $c_v=0$ for all but finitely many $v$. Varieties, line bundles, divisors and points are given by equations and coordinates in a projective embedding, and places by prime ideals or complex embeddings. We say that a real number, an integer or an $M_K$-constant is \emph{effectively computable in terms of} some data if an algorithm, fed with these data, returns a value for which the statement at hand holds, and for an $M_K$-constant also the finite set of places outside of which it vanishes. We say that it is \emph{explicit} if a formula for it in terms of numerical invariants of the data is given, here or in the cited sources. An explicit constant is effectively computable, but not conversely.

\begin{definition}\label{def:integral}
Let $D$ be an effective divisor on $A$ defined over $K$ and let $S\subset M_K$ be finite. We say that a set $R\subseteq(A\smallsetminus D)(K)$ is \emph{$S$-integral} if there is an $M_K$-constant $(\gamma_v)\ge0$ such that
\[
\lambda_{D,v}(P)\le\gamma_v\qquad\text{for all }P\in R\text{ and }v\notin S.
\]
The smallest such constant is given by $\gamma_v(R)=\sup_{P\in R}\max\{0,\lambda_{D,v}(P)\}$ for $v\notin S$, and we call $\gamma(R)=\sum_{v\notin S}n_v\gamma_v(R)$ the \emph{integrality defect} of $R$.
\end{definition}

For instance, the points of $A\smallsetminus D$ whose closures in a model over the ring of $S$-integers do not meet the closure of $D$ form an $S$-integral set \cite{Si87,Vo11}. Our main result is the following.

\begin{mainthm}\label{thm:A}
Let $D_1,\dots,D_n$ be ample effective divisors on $A$, defined over $K$, any $g$ of which have finite intersection. Let $D=D_1+\dots+D_n$, with Weil functions $\lambda_{D,v}=\sum_i\lambda_{D_i,v}$, let $r=\rk A(K)$ and $\kappa=1+((r+1)g+1)/g_0$, where $g_0$ is the smallest dimension of a nonzero abelian subvariety of $A_{\Kbar}$, and let $S\subset M_K$ be finite with $n>(g-1)|S|$. Then there are
\begin{itemize}
\item real numbers $a>0$, $b\ge0$, an integer $\nu\ge1$ and $M_K$-constants $(c_v)$, $(\delta_v)$ with $c_v,\delta_v\ge0$, effectively computable in terms of $A$, $L$, $D_1,\dots,D_n$ and the Weil functions $\lambda_{D_i,v}$,
\item real numbers $C_v\ge0$ for $v\in S$, effectively computable in terms of $A$, $L$, $D_1,\dots,D_n$, $v$ and a basis of $A(K)$ modulo torsion,
\end{itemize}
such that for every $S$-integral set $R\subseteq(A\smallsetminus D)(K)$ and every $P\in R$
\begin{equation}\label{eq:mainbound}
\hh(P)\ \le\ \max\Bigl\{2\beta,\ 2\alpha\bigl(2\log(2\alpha+\eu)+2\kappa\log2\kappa\bigr)^{\kappa}\Bigr\},
\end{equation}
where
\[
\alpha=\frac{\nu}{a}\sum_{v\in S}n_vC_v,\qquad\beta=\frac1a\Bigl(b+\gamma(R)+\sum_{v\in S}n_vc_v+\sum_{v\notin S}n_v\delta_v\Bigr).
\]
\end{mainthm}

Here $a$ and $b$ come from Lemma~\ref{lem:ample}, $\nu$ and $(c_v)$ from a bound for the proximity to the intersection points (Proposition~\ref{prop:loj}), and $(\delta_v)$ compares the Weil functions of the $D_i$ and $D$. The $C_v$ come from lower bounds for linear forms in abelian logarithms (Proposition~\ref{prop:baker}) and, as in \cite{BS13}, they are the only constants that depend on the Mordell--Weil group. Since $\log(2\alpha+\eu)\ge1$, \eqref{eq:mainbound} implies $\hh(P)\le\max\{2\beta,\,c(\kappa)\alpha(\log(2\alpha+\eu))^{\kappa}\}$ with $c(\kappa)=2(2+2\kappa\log2\kappa)^{\kappa}$, so the height is at most linear in the integrality defect and, up to a power of a logarithm, in $\sum_{v\in S}n_vC_v$. If $A$ is geometrically simple, then $\kappa=r+2+1/g$, and $\kappa\le(r+1)g+2$ in general. Theorem~\ref{thm:A} still holds if $g_0$ is replaced by any lower bound, such as $1$, which increases $\kappa$. If every place of $S$ is archimedean, \eqref{eq:mainbound} holds for every $\kappa>1$, with the $C_v$ depending also on $\kappa$ (Proposition~\ref{prop:baker}).

In the following corollaries, $r=\rk A(K)$, $S$-integrality is taken with respect to $D=D_1+\dots+D_n$ with $\lambda_{D,v}=\sum_i\lambda_{D_i,v}$, and the constants $a,b,\nu,(c_v),(\delta_v),(C_v)$ and the numbers $\alpha,\beta$ are those of Theorem~\ref{thm:A}. For $g=2$, the hypothesis on intersections says that no two of the $D_i$ have a common component, and the condition on $S$ is $n>|S|$. The first corollary bounds the $S$-integral points of an abelian surface minus $n>|S|$ ample curves, no two of which have a common component.

\begin{maincor}\label{cor:surface}
Let $A$ be an abelian surface over $K$, and let $D_1,\dots,D_n$ be ample effective divisors on $A$, defined over $K$, no two of which have a common irreducible component. If $n>|S|$, then every $P$ in an $S$-integral set $R\subseteq\bigl(A\smallsetminus(D_1\cup\dots\cup D_n)\bigr)(K)$ satisfies
\[
\hh(P)\ \le\ \max\Bigl\{2\beta,\ 2\alpha\bigl(2\log(2\alpha+\eu)+2\kappa\log2\kappa\bigr)^{\kappa}\Bigr\},
\]
with $\kappa=r+5/2$ if $A$ is geometrically simple and $\kappa=2r+4$ otherwise. If every place of $S$ is archimedean, the same holds for every $\kappa>1$, with the $C_v$ depending also on $\kappa$.
\end{maincor}

Let $C$ be a smooth projective curve of genus two over $K$. Every such curve is hyperelliptic \cite[Ch.~IV, \S5]{Har77}. In fact, its canonical linear system is a base-point-free pencil and defines a morphism $C\to\mathbb P^1$ of degree two, whose nontrivial automorphism over $\mathbb P^1$ is the hyperelliptic involution $\iota$. The six fixed points of $\iota$, which are the ramification points of this morphism, are called the \emph{Weierstrass points} of $C$. If $C$ is given by $y^2=f(x)$ with $f\in K[x]$ squarefree of degree five or six, then $\iota(x,y)=(x,-y)$, and the Weierstrass points are the points $(\alpha,0)$ with $f(\alpha)=0$, together with the point at infinity when $\deg f=5$ \cite[Ch.~1]{CF96}. In particular, $C$ has a $K$-rational Weierstrass point when $\deg f=5$ or $f$ has a root in $K$. The Jacobian $J$ of $C$ is an abelian surface, and every point of $J$ is the class of a divisor of degree zero on $C$ \cite[Ch.~11]{BL04}, \cite[Ch.~2]{CF96}.

Let $P_0\in C(K)$ and let $W\subset J$ be the image of $C$ under $P\mapsto[P-P_0]$. Since $W$ is an irreducible divisor defining a principal polarisation \cite[\S11.2]{BL04}, we show that distinct translates of $W$ share no component. The next corollary bounds the $S$-integral points of $J$ minus $n>|S|$ distinct translates of $W$, and makes the bound more precise for $K=\QQ$ and $S=\{\infty\}$.

\begin{maincor}\label{cor:jacobian}
Let $R_1,\dots,R_n\in J(K)$ be distinct. If $n>|S|$, the points of every $S$-integral set $R\subseteq\bigl(J\smallsetminus\bigcup_i(W+R_i)\bigr)(K)$ satisfy the bound of Corollary~\ref{cor:surface}. In particular, for $K=\QQ$, $S=\{\infty\}$ and $R_0\in J(\QQ)\smallsetminus\{0\}$, every $P$ in an integral set $R\subseteq\bigl(J\smallsetminus(W\cup(W+R_0))\bigr)(\QQ)$ satisfies, for every $\kappa>1$,
\[
\hh(P)\ \le\ \max\Bigl\{2\beta,\ 2\alpha_\kappa\bigl(2\log(2\alpha_\kappa+\eu)+2\kappa\log2\kappa\bigr)^{\kappa}\Bigr\},\qquad\alpha_\kappa=\frac{\nu}{a}\,C_\infty(\kappa),
\]
where $C_\infty(\kappa)$ is the maximum, over the points $y$ of $W\cap(W+R_0)$, of the constants $C_{y,\infty}$ of Proposition~\ref{prop:baker} for this $\kappa$.
\end{maincor}

When $C$ has a $K$-rational Weierstrass point $w_1$, the divisor $\Theta=\{[P-w_1]:P\in C\}$ is symmetric, that is, $[-1]\Theta=\Theta$, and its sixteen translates by $2$-torsion points are the symmetric theta divisors. We prove that any two of them meet transversally in exactly two points of $J[2]$ (Proposition~\ref{prop:tropes}). Moreover every point of $J[2]$ lies on exactly six of them \cite{CF96}. The following corollary bounds the $S$-integral points of $J$ minus $n>|S|$ symmetric theta divisors, with $\nu=1$ and with proximity only to $2$-torsion points.

\begin{maincor}\label{cor:tropes}
Let $T_1,\dots,T_n\in J[2](K)$ be distinct and $D=\sum_i(\Theta+T_i)$. If $n>|S|$, the points of every $S$-integral set $R\subseteq(J\smallsetminus D)(K)$ satisfy the bound of Corollary~\ref{cor:surface} with $\nu=1$, where each $C_v$ only bounds the proximity to the points of $J[2]$.
\end{maincor}

If $J[2]\subseteq J(K)$, then with all sixteen symmetric theta divisors the corollary applies as soon as $|S|\le15$. Since every point of $J[2]$ lies on exactly six of them, any seven have empty intersection, and Runge's method alone, in the form recalled after Theorem~\ref{thm:sub}, requires $16>6|S|$, that is, $|S|\le2$. For $g=1$ the hypothesis on intersections is automatically satisfied and $n>(g-1)|S|$ holds for every $S$, and we have the following.

\begin{maincor}\label{cor:elliptic}
Let $E/K$ be an elliptic curve and $D$ a nonzero effective divisor on $E$ defined over $K$. For every finite $S\subset M_K$, every $P$ in an $S$-integral set $R\subseteq(E\smallsetminus\Supp D)(K)$ satisfies
\[
\hh(P)\ \le\ \max\Bigl\{2\beta,\ 2\alpha\bigl(2\log(2\alpha+\eu)+2\kappa\log2\kappa\bigr)^{\kappa}\Bigr\},\qquad\kappa=r+3,
\]
with any $\kappa>1$ if every place of $S$ is archimedean, and with $\nu=1$ if $D$ is reduced.
\end{maincor}

Corollary~\ref{cor:elliptic} is not new. The effective Siegel theorem for curves of genus one goes back to Baker and Coates \cite{BC70} and, over number fields, to Schmidt \cite{Sc92}. Along Lang's elliptic-logarithm route, which our proof follows, Bosser and Surroca \cite{BS13} made the bound fully explicit by means of David's lower bounds \cite{Da95} and a $p$-adic analogue announced by Hirata-Kohno. Our $C_v$ are effectively computable but not explicit, so we do not recover their constants. On the other hand our bound has the same shape for every $D$, and Theorem~\ref{thm:B} isolates the elementary part of their argument.

The method also applies to subvarieties of $A$, their dimension playing the role of $g$. On a closed subvariety $X\subseteq A$, Weil functions, heights and $S$-integral sets are defined as on $A$.

\begin{mainthm}\label{thm:sub}
Let $X\subseteq A$ be a closed subvariety of dimension $m\ge1$ defined over $K$, and let $D_1,\dots,D_n$ be effective Cartier divisors on $X$, ample on $X$ and defined over $K$, any $m$ of which have finite intersection. Let $D=D_1+\dots+D_n$, let $r$, $g_0$ and $\kappa$ be as in Theorem~\ref{thm:A}, and let $S\subset M_K$ be finite with $n>(m-1)|S|$. Then every $P$ in an $S$-integral set $R\subseteq(X\smallsetminus D)(K)$ satisfies \eqref{eq:mainbound}, where
\begin{itemize}
\item $a,b,\nu,(c_v),(\delta_v)$ are effectively computable in terms of $A$, $X$, $L$, $D_1,\dots,D_n$ and the Weil functions $\lambda_{D_i,v}$,
\item the $C_v$ are effectively computable in terms of $A$, $X$, $L$, $D_1,\dots,D_n$, $v$ and a basis of $A(K)$ modulo torsion,
\end{itemize}
and $\alpha,\beta$ are defined from them as in Theorem~\ref{thm:A}. If every place of $S$ is archimedean, the same holds for every $\kappa>1$, with the $C_v$ depending also on $\kappa$.
\end{mainthm}

For $m=1$ both hypotheses are automatic and Runge's step is not needed, since $D$ is finite. Thus the $S$-integral points of a curve $X\subseteq A$ minus a nonzero effective divisor have effectively bounded height, as Hirata-Kohno proved for curves in their Jacobians \cite{HK93}, and Corollary~\ref{cor:elliptic} is the case $X=A$. Besides Theorem~\ref{thm:A}, the new cases are those with $2\le m<g$, where Runge's method requires $n>m|S|$ and divisors any $m+1$ of which have empty intersection \cite{Le08}.

For example, let $C$ be a smooth projective curve of genus $g\ge3$ over $K$ that is not hyperelliptic, that is, admits no morphism of degree two to $\mathbb P^1$, $J$ its Jacobian, and $C^{(2)}$ its symmetric square, whose points are the effective divisors of degree two on $C$. A point of $C^{(2)}(K)$ is a sum $x+y$ of two points of $C(K)$ or of two conjugate points of $C$ over a quadratic extension of $K$. For $z\in C(K)$ we put $\Delta_z=\{z+x:x\in C\}$. By Theorem~\ref{thm:weil}(f), applied to $C\times C\to C^{(2)}$, we have $\lambda_{\Delta_z,v}(x+y)=\lambda_{z,v}(x)+\lambda_{z,v}(y)+O(1)$. If $y$ is the conjugate of $x$ and $v$ splits in $K(x)$, then $\lambda_{z,v}(y)$ is the Weil function of $x$ at the other place of $K(x)$ above $v$. Since Weil functions are bounded below, a set of points of $C^{(2)}\smallsetminus\bigcup_i\Delta_{z_i}$ is therefore $S$-integral if and only if the $\lambda_{z_i,w}(x)$ are bounded above uniformly in the set, for all $i$ and all places $w$ of $K(x)$ not above $S$. The next corollary bounds the height of the $S$-integral points of degree at most two on $C$ minus $n>|S|$ rational points, through their images in $J$.

\begin{maincor}\label{cor:quadratic}
Let $z_1,\dots,z_n\in C(K)$ be distinct, and let $\psi:C^{(2)}\to J$ be the map $x+y\mapsto[x+y-2z_1]$. If $n>|S|$, then every $x+y$ in an $S$-integral set $R\subseteq\bigl(C^{(2)}\smallsetminus\bigcup_i\Delta_{z_i}\bigr)(K)$ satisfies
\[
\hh\bigl(\psi(x+y)\bigr)\ \le\ \max\Bigl\{2\beta,\ 2\alpha\bigl(2\log(2\alpha+\eu)+2\kappa\log2\kappa\bigr)^{\kappa}\Bigr\},
\]
with the constants of Theorem~\ref{thm:sub} for $A=J$, $X=\psi(C^{(2)})$ and $D_i=\psi(\Delta_{z_i})$. Here $\nu=1$, and each $C_v$ only bounds the proximity to the points $\psi(z_i+z_j)\in J(K)$, $i<j$.
\end{maincor}

We show that any two of the curves $\Delta_{z_i}$ meet in one point and that no three meet. Hence Runge's method alone would only apply for $n>2|S|$. If $C$ is bielliptic, that is, admits a morphism of degree two onto an elliptic curve, then $\psi(C^{(2)})$ contains elliptic curves, and $C$ may have infinitely many quadratic points. Corollary~\ref{cor:quadratic} bounds the integral ones.

Runge's method alone needs no information on the Mordell--Weil group. Theorem~\ref{thm:A} is effective once a basis of $A(K)$ modulo torsion is known. The field enters through the places of $S$ and the Mordell--Weil group. The case of an irreducible ample divisor, such as the theta divisor, remains out of reach. In fact, an integral point may then approach a hypersurface, to which linear forms in logarithms do not seem to apply.

For curves, Surroca \cite{Su07} deduced effective forms of Siegel's theorem from the $abc$ conjecture, by means of a Belyi map. Her bounds involve neither a basis of the Mordell--Weil group nor any condition on the points at infinity. In higher dimension, Vojta's conjecture with truncated counting functions plays this role. Since every subvariety of $A$ not contained in $D$ is of log general type relative to $D$, a descent of Vojta \cite{Vo98} bounds the height of every $S$-integral point of $X\smallsetminus D$ over a field $F$ of bounded degree linearly in $\frac1{[F:\QQ]}\bigl(\sum_{w\in S}\log\Nm w+\log|\operatorname{disc}(F)|\bigr)$, with no condition on $n$ \cite[Thm.~B]{OA26}. A proof of an effective form of this conjecture for points of bounded degree is given in a recent preprint of OpenAI \cite[Thm.~A]{OA26}, see also the announcement of Alp\"oge \cite{Al26}. If it holds, these bounds are unconditional and effective. The bounds of Theorems~\ref{thm:A} and~\ref{thm:sub} are of a different nature. As in the work of Bosser and Surroca \cite{BS13}, they come from lower bounds for linear forms in logarithms, depend on a basis of $A(K)$ modulo torsion, and are unconditional.

Sections~\ref{sec:weil} and~\ref{sec:loj} contain preliminaries on Weil functions and on proximity to intersections, and Section~\ref{sec:baker} shows that rational points cannot approach a fixed algebraic point quickly. Theorem~\ref{thm:A} is proved in Section~\ref{sec:runge}, Corollaries~\ref{cor:surface}--\ref{cor:elliptic} in Sections~\ref{sec:runge} and~\ref{sec:surfaces}, and Theorem~\ref{thm:sub} and Corollary~\ref{cor:quadratic} in Section~\ref{sec:sub}.

\section{Weil functions and heights}\label{sec:weil}

\subsection{Weil functions of closed subschemes}

We say that a family of functions $(f_v)_{v\in M_K}$ is \emph{$M_K$-bounded} if there is an $M_K$-constant $(c_v)$ such that $|f_v|\le c_v$ for all $v$, and we write $O(1)$ for such a family. All $M_K$-constants below are effectively computable in terms of the objects involved. For the Weil functions of Theorem~\ref{thm:weil} this follows from the proofs in \cite{Si87}, together with an effective Nullstellensatz \cite{Ko88,KPS01}.

We use Silverman's theorem, which attaches Weil functions to closed subschemes.

\begin{theorem}[Silverman \cite{Si87}, see also \cite{Vo11}]\label{thm:weil}
Let $X$ be a projective variety over $K$. To every closed subscheme $Y\subseteq X$ there is attached a family of functions $\lambda_{Y,v}:X(\CC_v)\smallsetminus Y\to\RR$, $v\in M_K$, unique up to $O(1)$, with the following properties.
\begin{enumerate}[label=\textup{(\alph*)}]
\item If $Y$ is an effective Cartier divisor, $\lambda_{Y,v}$ is a Weil function for $Y$ in the usual sense.
\item $\lambda_{Y\cap Y',v}=\min\{\lambda_{Y,v},\lambda_{Y',v}\}+O(1)$, where $Y\cap Y'$ has ideal $\mathcal I_Y+\mathcal I_{Y'}$.
\item $\lambda_{Y+Y',v}=\lambda_{Y,v}+\lambda_{Y',v}+O(1)$, where $Y+Y'$ has ideal $\mathcal I_Y\mathcal I_{Y'}$.
\item If $Y\subseteq Y'$, then $\lambda_{Y,v}\le\lambda_{Y',v}+O(1)$.
\item $\lambda_{Y,v}$ is bounded below by an $M_K$-constant, and $\lambda_{\emptyset,v}=O(1)$.
\item If $\varphi:X'\to X$ is a morphism of projective varieties, then $\lambda_{\varphi^*Y,v}=\lambda_{Y,v}\circ\varphi+O(1)$.
\item If $U\subseteq X$ is an affine open set and $f_1,\dots,f_m\in\cO(U)$ generate the ideal of $Y\cap U$, then $\lambda_{Y,v}=-\log\max_j|f_j|_v+O(1)$ on every subset of $U(\CC_v)$ that is bounded in $U$.
\end{enumerate}
The same holds over a finite extension $K'$ of $K$, with $M_{K'}$ in place of $M_K$.
\end{theorem}

For a point $y\in X(\Kbar)$ we write $\lambda_{y,v}$ for the Weil function of the reduced closed point $\{y\}$, defined over $K(y)$ and evaluated through the fixed extension of $v$ to $\Kbar$. We fix it once and for all as in \cite{Si87}, from generators of the ideal of $\{y\}$ on the standard affine charts of a fixed projective embedding of $X$, so that it is determined by $X$, the embedding and $y$.

We will show that for finitely many distinct points, the Weil function of their union is, up to $O(1)$, the largest of their Weil functions.

\begin{lemma}\label{lem:disjoint}
Let $Y\subset X$ be a finite reduced closed subscheme with $Y(\Kbar)=\{y_1,\dots,y_s\}$. Then $\lambda_{Y,v}=\max_j\lambda_{y_j,v}+O(1)$ on $X(\Kbar)\smallsetminus Y$.
\end{lemma}

\begin{proof}
Since the $y_j$ are distinct, the ideal of $Y$ is $\prod_j\mathcal I_{y_j}$, so $\lambda_{Y,v}=\sum_j\lambda_{y_j,v}+O(1)$ by Theorem~\ref{thm:weil}(c). By (b) and (e), we have $\min\{\lambda_{y_j,v},\lambda_{y_{j'},v}\}=O(1)$ for $j\ne j'$, and the $\lambda_{y_j,v}$ are bounded below, so the sum is the maximum up to $O(1)$.
\end{proof}

\subsection{Heights}

For an effective divisor $D$ on $A$ defined over $K$ we put $h_D(P)=\sum_vn_v\lambda_{D,v}(P)$ for $P\in(A\smallsetminus D)(K)$. This is a Weil height for $D$. The sum is finite for each $P$, because $\lambda_{D,v}(P)=0$ for all but finitely many $v$ once the Weil functions come from a model.

On a closed subvariety $X\subseteq A$ defined over $K$, Weil functions and heights of effective Cartier divisors are defined in the same way. We will show that for an ample divisor the height is bounded below by a multiple of the N\'eron--Tate height.

\begin{lemma}\label{lem:ample}
Let $X\subseteq A$ be a closed subvariety defined over $K$, possibly $X=A$, and let $D$ be an effective Cartier divisor on $X$, defined over $K$ and ample on $X$. There are real numbers $a>0$ and $b\ge0$, effectively computable in terms of $A$, $X$, $L$, $D$ and $\lambda_{D,v}$, with
\[
h_D(P)\ge a\,\hh(P)-b\qquad\text{for all }P\in(X\smallsetminus D)(K).
\]
\end{lemma}

\begin{proof}
This is the standard comparison of heights for ample divisors \cite[Ch.~2]{BG}, \cite{Vo11}, with $a=1/k$ for any $k\ge1$ such that $\cO_X(kD)\otimes L|_X^{-1}$ is generated by global sections. Such a $k$ is found by a finite computation, and the constants in the comparison and in $\hh-h_L=O(1)$ are effective.
\end{proof}

\section{Proximity to a finite intersection}\label{sec:loj}

We will show that a point that is $v$-adically close to each of $E_1,\dots,E_k$ must be close to their intersection. When this intersection is finite, the following proposition makes this precise. In fact, it controls the smallest of the $\lambda_{E_i,v}$ by the proximity to the intersection points. Over $\CC$, with local equations $f_i$ of the $E_i$, this is a form of the \L ojasiewicz inequality, which bounds $\max_i|f_i|$ from below by a power of the distance to the common zeros of the $f_i$.

\begin{proposition}\label{prop:loj}
Let $X$ be a projective variety over $K$, and let $E_1,\dots,E_k$ be effective Cartier divisors on $X$, defined over $K$, whose intersection has finite support $Y$. There are an integer $\nu\ge1$ and an $M_K$-constant $(c_v)$ with $c_v\ge0$, both effectively computable in terms of $X$, the $E_i$ and their Weil functions, such that for every $v\in M_K$ and every $P\in X(\Kbar)\smallsetminus(E_1\cup\dots\cup E_k)$,
\[
\min_{1\le i\le k}\lambda_{E_i,v}(P)\ \le\ \nu\,\max\Bigl\{0,\ \max_{y\in Y(\Kbar)}\lambda_{y,v}(P)\Bigr\}+c_v .
\]
If $Y$ is empty, the inner maximum is omitted.
\end{proposition}

\begin{proof}
Let $Z=E_1\cap\dots\cap E_k$ be the scheme-theoretic intersection, with ideal $\mathcal J=\sum_i\mathcal I_{E_i}$, and let $Y$ also denote the reduced subscheme on its support, with ideal $\mathcal I$. Since $\sqrt{\mathcal J}=\mathcal I$ and $X$ is noetherian, there is $\nu\ge1$ with $\mathcal I^\nu\subseteq\mathcal J$. It can be computed on a finite affine cover by the effective Nullstellensatz \cite{Ko88}. Thus $Z\subseteq\nu Y$, where $\nu Y$ is the subscheme with ideal $\mathcal I^\nu$. By Theorem~\ref{thm:weil}(b), (d) and (c), we have
\[
\min_i\lambda_{E_i,v}=\lambda_{Z,v}+O(1)\le\lambda_{\nu Y,v}+O(1)=\nu\,\lambda_{Y,v}+O(1).
\]
If $Y\neq\emptyset$, Lemma~\ref{lem:disjoint} implies $\lambda_{Y,v}=\max_y\lambda_{y,v}+O(1)$. If $Y=\emptyset$, then $\lambda_{Z,v}=O(1)$ by (e). Replacing each $c_v$ by $\max\{c_v,0\}$ we may assume $c_v\ge0$.
\end{proof}

If the $E_i$ meet transversally at every point of $Y$, then $\mathcal J=\mathcal I$, and we may take $\nu=1$.

\section{Rational points near an algebraic point}\label{sec:baker}

\subsection{Linear forms in logarithms}

For a commutative algebraic group $G$ over a number field and a place $w$, we write $\exp_{G,w}$ for the exponential map of the Lie group $G(\CC_w)$, defined on all of $\Lie G\otimes\CC_w$ if $w$ is archimedean and on a neighbourhood of $0$ if $w$ is ultrametric. Our archimedean input is the following theorem, which we apply with $G$ a power of $A$.

\begin{theorem}[Philippon--Waldschmidt \cite{PW88}, Hirata-Kohno \cite{HK91}]\label{thm:PW}
Let $G$ be a commutative algebraic group of dimension $k\ge2$ defined over $\Qbar$, with a fixed basis of $\Lie G$ over $\Qbar$ and corresponding coordinates $z_1,\dots,z_k$. We fix an embedding $\Qbar\subset\CC$, a number field $F$, and a vector $u\in\Lie G\otimes\CC$ with $\exp_G(u)\in G(\Qbar)$. There is a real number $c>0$, effectively computable in terms of $G$, the basis, $[F:\QQ]$, $\|u\|$ and the height of $\exp_G(u)$, with the following property. Let $\Lambda=\beta_1z_1+\dots+\beta_kz_k$ with $\beta_i\in F$, and let $B\ge\eu^{\eu}$ with $\log B\ge\max_ih(\beta_i)$. If $\Lambda(u)\ne0$, then
\[
\log|\Lambda(u)|\ \ge\ -c\,\log B\,(\log\log B)^{k+1}.
\]
\end{theorem}

The first such bound for arbitrary commutative algebraic groups is due to Philippon and Waldschmidt \cite{PW88}, and the dependence on $B$ above to Hirata-Kohno \cite{HK91}. Since $(\log\log B)^{k+1}\le c_{k,\varepsilon}(\log B)^{\varepsilon}$ for every $\varepsilon>0$, we use the theorem in the form
\[
\log|\Lambda(u)|\ \ge\ -c'(\log B)^{\kappa'}\qquad\text{for every }\kappa'>1,
\]
with $c'$ depending also on $\kappa'$.
The vector $u$ may contain periods, that is, components whose exponential is $0$. For Jacobians of genus two curves, see \cite[Thm.~1.6]{Vog06} for explicit constants.

At ultrametric places we use the following theorem of Gaudron on the rational case of the theory, where the linear forms come from algebraic subgroups.

\begin{theorem}[Gaudron {\cite[Thm.~1.1]{Ga07}}]\label{thm:gaudron}
Let $k$ be a number field, $w$ a place of $k$, and $G$ a commutative algebraic group of dimension $\ell$ over $k$, with a fixed basis of $\Lie G$ over $k$ and the induced norm on $\Lie G\otimes\CC_w$. Let $\mathcal T_w\subseteq\Lie G\otimes\CC_w$ be the domain of $\exp_{G,w}$ as in \cite[\S1.1]{Ga07}. This domain is all of $\Lie G\otimes\CC_w$ if $w$ is archimedean, and, if $w$ is ultrametric, an open subgroup containing a ball $\{\|z\|_w<r_w\}$, $r_w>0$, on which $\exp_{G,w}$ is an analytic isomorphism onto its image. Let $p\in G(k)$ and $u\in\mathcal T_w$ with $\exp_{G,w}(u)=p$. Assume that $\ZZ p$ intersects every proper algebraic subgroup of $G$ only in $0$. Let $H\subsetneq G$ be a connected algebraic subgroup, $V=\Lie H$, $t=\codim V\ge1$, and let $b\ge\eu$ with $\log b\ge h(V)$, the Schmidt height. Then
\[
\log d_w(u,V)\ \ge\ -c_3\,(\log b)^{1+\frac{\ell+1}t}\max\{1,h(p)\}^{\ell/t},
\]
where $d_w$ is the distance to $V\otimes\CC_w$, $h(V)$ is computed in the fixed basis of $\Lie G$, and $c_3$ is effectively computable in terms of $G$, the basis, $k$, $w$ and $\|u\|_w$.
\end{theorem}

To apply Theorem~\ref{thm:gaudron}, we need a point whose multiples avoid every proper algebraic subgroup. The following lemma shows that a suitable multiple of a point of infinite order has this property in the identity component of its Zariski closure.

\begin{lemma}\label{lem:dense}
Let $G$ be an abelian variety over $k$ and $p\in G(k)$ a point of infinite order. Let $G_p$ be the Zariski closure of $\ZZ p$, $G'$ its identity component and $m_0=[G_p:G']$. For every nonzero multiple $p'$ of $m_0p$, the group $\ZZ p'$ intersects every proper algebraic subgroup of $G'$ only in $0$.
\end{lemma}

\begin{proof}
The Zariski closure of a subgroup of an algebraic group is an algebraic subgroup \cite[Ch.~I, \S2.1]{Bo91}. For $j\ne0$, the closure of $\ZZ jp'$ has finite index in $G_p$ and is contained in $G'$, because $m_0p\in G'$, so it equals $G'$ since $G'$ is connected. Hence $jp'$ lies in no proper algebraic subgroup of $G'$, and $jp'\ne0$ since $p$ has infinite order.
\end{proof}

We also compare the distance from a vector to the kernel of a linear map with the norm of its image, uniformly in the size of the coefficients.

\begin{lemma}\label{lem:cramer}
Let $k'$ be a number field, $w$ a place of $k'$, and $\pi:k'^{\,a}\to k'^{\,b}$ a nonzero linear map whose matrix has entries in $\cO_{k'}$ of absolute value at most $\mathcal H\ge1$ at every archimedean place. Equip both spaces with the sup norm at $w$ if $w$ is ultrametric and with the hermitian norm if $w$ is archimedean. Then for every $u\in\CC_w^a$,
\[
d_w(u,\ker\pi)\ \le\ c\,\mathcal H^{c'}\,\|\pi(u)\|_w,
\]
with $c,c'$ depending only on $a$, $b$ and $[k':\QQ]$.
\end{lemma}

\begin{proof}
Let $t$ be the rank of $\pi$. We choose rows $I$ and columns $J$ with $|I|=|J|=t$ such that the minor $\Delta=\det\pi_{IJ}$ is nonzero. The projection to the coordinates in $I$ is injective on the image of $\pi$, because the rows in $I$ span the row space. Let $x$ be the vector supported on $J$ with $x_J=\pi_{IJ}^{-1}\pi(u)_I$. Then $\pi(x)$ and $\pi(u)$ lie in the image and have the same $I$-coordinates, so $\pi(x)=\pi(u)$ and $u-x\in\ker\pi$. By Cramer's rule, we have $\|x\|_w\le c\,\mathcal H^{t-1}|\Delta|_w^{-1}\|\pi(u)\|_w$. Since $\Delta\in\cO_{k'}\smallsetminus\{0\}$, the product formula implies $|\Delta|_w\ge(t!\,\mathcal H^t)^{-[k':\QQ]}$.
\end{proof}

\subsection{Local logarithms}

We will see in the next lemma that near the origin, at archimedean and at ultrametric places, the Weil function of $0$ is $-\log$ of the norm of a logarithm of the point.

\begin{lemma}\label{lem:local}
Let $k'$ be a number field, $w$ a place of $k'$, and $A$ an abelian variety over $k'$, with a fixed basis of $\Lie A$ over $k'$.
\begin{enumerate}[label=\textup{(\alph*)}]
\item If $w$ is archimedean, let $\Omega\subset\Lie A\otimes\CC$ be the period lattice. There are $\rho>0$ and $c\ge0$ such that $|\lambda_{0,w}(\exp u)+\log\|u\||\le c$ for $0<\|u\|\le\rho$, and $\lambda_{0,w}(\exp u)\le c$ whenever $\|u-\omega\|\ge\rho$ for all $\omega\in\Omega$.
\item If $w$ is ultrametric, there are an open subgroup $W\subseteq A(k'_w)$ of finite index $M_W$ and $c\ge0$ with the following properties. There is an injective analytic homomorphism $\log_w:W\to\Lie A\otimes k'_w$ whose image lies in a given ball $\{\|z\|_w<r\}$, $r>0$, with $\exp_{A,w}\circ\log_w=\mathrm{id}_W$. Moreover $|\lambda_{0,w}(Q)+\log\|\log_wQ\|_w|\le c$ for $Q\in W\smallsetminus\{0\}$, and $\lambda_{0,w}(Q)\le c$ for $Q\in A(k'_w)\smallsetminus W$.
\end{enumerate}
\end{lemma}

\begin{proof}
Let $U$ be an affine neighbourhood of $0$ and $x_1,\dots,x_m$ generators of the maximal ideal of $0$ in $\cO(U)$. By Theorem~\ref{thm:weil}(g), we have $\lambda_{0,w}=-\log\max_j|x_j|_w+O(1)$ on a bounded neighbourhood of $0$. Since the $x_j$ generate $\mathfrak m_0/\mathfrak m_0^2$, some $g$ of them form local analytic coordinates at $0$. The exponential map is a local analytic isomorphism at $0$ with differential the identity, so $\max_j|x_j(\exp u)|_w$ is comparable to $\|u\|_w$ for small $u$. The complement of a neighbourhood of $0$ in the compact group $A(k'_w)$ is compact and avoids $0$, so $\lambda_{0,w}$ is bounded there. In the archimedean case this implies (a). In the ultrametric case, $A(k'_w)$ is a compact $w$-adic Lie group and the logarithm is a local analytic isomorphism near $0$ \cite[Part~II, Ch.~V]{Se65}. We take for $W$ a sufficiently small open subgroup on which $\log_w$ is defined and injective and inverse to $\exp_{A,w}$, on which the comparison above holds, and whose image under $\log_w$ lies in the given ball. This is possible because $\log_w$ is continuous with $\log_w(0)=0$. The subgroup $W$ has finite index because $A(k'_w)$ is compact.
\end{proof}

\subsection{The approximation estimate}

Let $r=\rk A(K)$, and let $P_1,\dots,P_r$ be points forming a basis of $A(K)$ modulo torsion. Let $\mu>0$ be the smallest eigenvalue of the Gram matrix $(\langle P_k,P_l\rangle)$ of the N\'eron--Tate pairing. Every $P\in A(K)$ can be written $P=\sum_kn_kP_k+\tau$ with $n_k\in\ZZ$ and $\tau\in A(K)_{\rm tors}$, and then
\begin{equation}\label{eq:N}
N(P):=\max_k|n_k|\le\bigl(\hh(P)/\mu\bigr)^{1/2}.
\end{equation}

We can now state the transcendence input of the paper. In fact, we will show that a rational point of large height cannot be very close to a fixed algebraic point.

\begin{proposition}\label{prop:baker}
Let $y\in A(\Kbar)$ and $v\in M_K$, let $g_0$ be the smallest dimension of a nonzero abelian subvariety of $A_{\Kbar}$, and let $\kappa=1+((r+1)g+1)/g_0$. There is a real number $C_{y,v}$, effectively computable in terms of $A$, $L$, $y$, $v$ and $P_1,\dots,P_r$, such that
\[
\lambda_{y,v}(P)\ \le\ C_{y,v}\bigl(\log(\eu+\hh(P))\bigr)^{\kappa}\qquad\text{for all }P\in A(K)\smallsetminus\{y\}.
\]
If $v$ is archimedean, the same holds with any $\kappa'>1$ in place of $\kappa$ and $C_{y,v}$ depending on $\kappa'$.
\end{proposition}

\begin{proof}
If $r=0$, then $A(K)$ is finite, and $C_{y,v}=\max\{0,\max_{P\in A(K)\smallsetminus\{y\}}\lambda_{y,v}(P)\}$ works. So we may assume $r\ge1$. Let $K'=K(y)$ and let $w$ be the place of $K'$ given by the fixed extension of $v$. We fix a basis of $\Lie A$ over $K$. Since $A(K)_{\rm tors}$ is finite, it suffices to treat the points $P=\sum_kn_kP_k+\tau$ with a fixed torsion point $\tau$. We put $y_\tau=y-\tau$ and
\[
p=(P_1,\dots,P_r,y_\tau)\in A^{r+1}(K'),\qquad\varphi(x_1,\dots,x_{r+1})=\sum_{k\le r}n_kx_k-x_{r+1},
\]
so that $Q:=P-y=\varphi(p)\neq0$, and let $\Phi=d\varphi$ be the linear map $(z_1,\dots,z_{r+1})\mapsto\sum_kn_kz_k-z_{r+1}$. Translation by $y$ is an isomorphism defined over $K'$ that carries $0$ to $y$, so by Theorem~\ref{thm:weil}(f) we have $\lambda_{y,w}(P)=\lambda_{0,w}(Q)+O(1)$. We write $N=N(P)$. By \eqref{eq:N} it suffices to prove $\lambda_{0,w}(Q)\le c\,(\log(\eu+N))^{\kappa}$ with $c$ independent of $P$.

Suppose first that $v$ is archimedean. We choose logarithms $u_1,\dots,u_r$ of $P_1,\dots,P_r$ and $u_{r+1}$ of $y_\tau$, and a $\ZZ$-basis $\omega_1,\dots,\omega_{2g}$ of $\Omega$. Then
\[
w_0=\sum_kn_ku_k-u_{r+1}
\]
is a logarithm of $Q$. Let $\omega\in\Omega$ be a period nearest to $w_0$. By Lemma~\ref{lem:local}(a), we have $\lambda_{0,w}(Q)\le c$ if $\|w_0-\omega\|\ge\rho$, and $\lambda_{0,w}(Q)\le-\log\|w_0-\omega\|+c$ otherwise. In the latter case, we write $\omega=\sum_jm_j\omega_j$. Since $\|\omega\|\le\|w_0\|+\rho$ and $\|w_0\|\le(rN+1)\max_k\|u_k\|$, we have $|m_j|\le c_1(N+1)$ for all $j$. Let
\[
G=A^{\,r+1+2g},\qquad U=(u_1,\dots,u_{r+1},\omega_1,\dots,\omega_{2g})\in\Lie G\otimes\CC,
\]
so that $\exp_G(U)=(p,0,\dots,0)\in G(K')$ and $U$ does not depend on $P$. For $1\le i\le g$, let $L_i$ be the $i$-th coordinate of the linear map
\[
Z\longmapsto\sum_kn_kZ_k-Z_{r+1}-\sum_jm_jZ_{r+1+j}.
\]
Its coefficients, in the product basis, are integers bounded by $c_1(N+1)$, and $L_i(U)$ is the $i$-th coordinate of $w_0-\omega$, which is nonzero since $\exp(w_0-\omega)=Q\neq0$. Thus $L_i(U)\ne0$ for some $i$, and Theorem~\ref{thm:PW} with $F=\QQ$ and $B=c_1(N+2)+\eu^{\eu}$ implies
\[
\log\|w_0-\omega\|\ \ge\ \log|L_i(U)|-c\ \ge\ -c\,(\log(\eu+N))^{\kappa'}
\]
for every $\kappa'>1$. Hence $\lambda_{0,w}(Q)\le c\,(\log(\eu+N))^{\kappa'}+c$, which implies the claim for archimedean $v$, and the bound with exponent $\kappa$ by taking $\kappa'=\kappa>1$.

Suppose now that $v$ is ultrametric. Let $G_p$ be the Zariski closure of $\ZZ p$ in $A^{r+1}$, let $G'$ be its identity component, an abelian subvariety defined over $K'$, and let $m_0=[G_p:G']$. The domain $\mathcal T_w$ of $\exp_{G',w}$ contains a ball $\{\|z\|_w<r_w\}$ for the norm defined by a basis of $\Lie G'$, and this norm is equivalent to the restriction of the norm of $\Lie A^{r+1}\otimes K'_w$. Hence we may choose $W$ in Lemma~\ref{lem:local}(b), depending only on $A$, $p$ and $w$, so that $\log_w(W^{r+1})\cap(\Lie G'\otimes K'_w)$ lies in this ball. We put $M=m_0M_W$. If $Q\notin W$, then $\lambda_{0,w}(Q)\le c$. If $Q\in W$, then $MQ\in W$, $MQ\neq0$ since $\log_w$ is injective on $W$, and $\|\log_w(MQ)\|_w=\|M\log_wQ\|_w\le\|\log_wQ\|_w$, so
\[
\lambda_{0,w}(Q)\le-\log\|\log_w(MQ)\|_w+c .
\]
We put $p'=Mp\in G'(K')\cap W^{r+1}$ and $u=\log_w(p')$. The restriction of $\log_w$ to the open subgroup $G'(K'_w)\cap W^{r+1}$ is an analytic homomorphism to $\Lie A^{r+1}\otimes K'_w$ whose differential is the inclusion of $\Lie G'$, so it coincides with the logarithm of $G'$. In fact, two analytic homomorphisms to a torsion-free group with the same differential agree on an open subgroup, hence everywhere. Thus $u\in\Lie G'\otimes K'_w$, $u$ lies in the ball above and hence in $\mathcal T_w$, it does not depend on $P$, and since $\log_w$ is a homomorphism, we have
\[
\log_w(MQ)=\log_w(\varphi(p'))=\Phi(u).
\]
Let $\pi=\Phi|_{\Lie G'}$ and $V=\ker\pi$. Then $V=\Lie H$ with $H=(G'\cap\ker\varphi)^0$, and $t=\codim_{\Lie G'}V$ is the dimension of $\pi(\Lie G')$. Since $\varphi|_{G'}:G'\to\varphi(G')$ is a surjective homomorphism of abelian varieties, we have $\pi(\Lie G')=\Lie\varphi(G')$, and $\varphi(G')\neq0$ because it contains $MQ=\varphi(p')\neq0$, so $t=\dim\varphi(G')\ge g_0$.

We now bound the height of $V$. We choose a basis of $\Lie G'$ over $K'$ whose vectors have coordinates in $\cO_{K'}$ in the product basis of $\Lie A^{r+1}$. Then the matrix of $\pi$ has entries in $\cO_{K'}$ bounded by $c(N+1)$ at all archimedean places. Since $\ker\Phi$ is the orthogonal complement of the row space of the integer matrix $(n_1I_g,\dots,n_rI_g,-I_g)$, we have
\[
h(\ker\Phi)\le g\log\bigl((r+1)^{1/2}(N+1)\bigr),
\]
and by Schmidt's inequality $h(E\cap E')\le h(E)+h(E')$ \cite{Sch67}, the height of $V$ as a subspace of $\Lie A^{r+1}$ is at most $h(\Lie G')+h(\ker\Phi)$. If $\sigma$ is a fixed linear left inverse of the inclusion $\Lie G'\subseteq\Lie A^{r+1}$, the Pl\"ucker coordinates of $V$ in the basis of $\Lie G'$ are the images of those of $V\subseteq\Lie A^{r+1}$ under $\wedge^{\dim V}\sigma$, so the two heights differ by at most a constant. Hence we may take $\log b=c+g\log(N+2)$ in Theorem~\ref{thm:gaudron}.

Since $r\ge1$, the point $p$ has infinite order. By Lemma~\ref{lem:dense}, Theorem~\ref{thm:gaudron} applies to $(G',p',u,H)$, and since $\dim G'\le(r+1)g$, $t\ge g_0$ and $h(p')$ does not depend on $P$, we have
\[
\log d_w(u,V)\ \ge\ -c\,(\log(\eu+N))^{1+((r+1)g+1)/g_0}=-c\,(\log(\eu+N))^{\kappa}.
\]
By Lemma~\ref{lem:cramer}, we have $\log\|\pi(u)\|_w\ge\log d_w(u,V)-c\log(N+2)$. Therefore, we have
\[
\lambda_{0,w}(Q)\le c\,(\log(\eu+N))^{\kappa}+c,
\]
which proves the proposition.
\end{proof}

\begin{remark}\label{rem:mu}
As in \cite{BS13}, the proof uses $P$ only through $N(P)\le(\hh(P)/\mu)^{1/2}$. It implies $\lambda_{y,v}(P)\le C'_{y,v}(\log(\eu+\hh(P)/\mu))^{\kappa}$, where $C'_{y,v}$ depends on the basis $P_1,\dots,P_r$ only through the logarithms $u_k$, the points $P_k$, the group $G'$ and the index $m_0$, and not on $\mu$.
The group $G'$, the index $m_0$ and the integer $g_0$ can be computed from equations for $A$ and coordinates of $P_1,\dots,P_r$ and $y$, by the effective results of Masser \cite{Ma88} and of Masser and W\"ustholz \cite{MW93}.
\end{remark}

\section{Runge's pigeonhole and the proof of Theorem~\ref{thm:A}}\label{sec:runge}

We keep the notation of Theorem~\ref{thm:A}. Let $Y\subset A(\Kbar)$ be the union of the supports of all intersections of $g$ of the divisors $D_i$. It is finite by hypothesis. For $v\in S$ and $P\in(A\smallsetminus D)(K)$ we put
\[
\Lambda_v(P)=\max\Bigl\{0,\ \max_{y\in Y}\lambda_{y,v}(P)\Bigr\}.
\]
We use the following data.
\begin{enumerate}[label=\textup{(D\arabic*)}]
\item\label{D1} An integer $\nu\ge1$ and real numbers $c_v\ge0$, $v\in S$, such that $\min_{i\in I}\lambda_{D_i,v}(P)\le\nu\Lambda_v(P)+c_v$ for every $I\subseteq\{1,\dots,n\}$ with $|I|=g$, every $v\in S$ and every $P\in(A\smallsetminus D)(K)$.
\item\label{D2} A real number $\kappa\ge1$ and real numbers $C_v\ge0$, $v\in S$, such that $\Lambda_v(P)\le C_v(\log(\eu+\hh(P)))^{\kappa}$ for all $v\in S$ and $P\in(A\smallsetminus D)(K)$.
\item\label{D3} Real numbers $a>0$ and $b\ge0$ such that $h_{D_i}(P)\ge a\hh(P)-b$ for all $i$ and all $P\in(A\smallsetminus D)(K)$.
\item\label{D4} An $M_K$-constant $(\delta_v)$ with $\delta_v\ge0$ such that $\lambda_{D_i,v}\le\lambda_{D,v}+\delta_v$ on $A\smallsetminus D$ for all $i$ and all $v$.
\end{enumerate}
Here $\lambda_{D,v}=\sum_i\lambda_{D_i,v}$, as in Theorem~\ref{thm:A}. These data exist and are effectively computable. In fact, \ref{D1} follows from Proposition~\ref{prop:loj}, applied to each $g$-element set $I$, and \ref{D2}, with the exponent $\kappa$ of Proposition~\ref{prop:baker}, from that proposition applied to each $y\in Y$, since $Y\subseteq D$ and hence $P\neq y$ for $P\notin D$. Moreover \ref{D3} follows from Lemma~\ref{lem:ample}, and \ref{D4} holds because $\lambda_{D,v}-\lambda_{D_i,v}=\sum_{j\ne i}\lambda_{D_j,v}$ is bounded below by Theorem~\ref{thm:weil}(e).

The proof of Theorem~\ref{thm:A} uses only these four inequalities, so we state the result in this form.

\begin{theorem}\label{thm:B}
Assume \ref{D1}--\ref{D4} and $n>(g-1)|S|$. Let $R\subseteq(A\smallsetminus D)(K)$ be $S$-integral, with constants $(\gamma_v)$ as in Definition~\ref{def:integral}. Put
\[
\alpha=\frac{\nu}{a}\sum_{v\in S}n_vC_v,\qquad\beta=\frac1a\Bigl(b+\sum_{v\in S}n_vc_v+\sum_{v\notin S}n_v(\gamma_v+\delta_v)\Bigr).
\]
Then every $P\in R$ satisfies
\[
\hh(P)\ \le\ \max\Bigl\{2\beta,\ 2\alpha\bigl(2\log(2\alpha+\eu)+2\kappa\log2\kappa\bigr)^{\kappa}\Bigr\}.
\]
\end{theorem}

The bound comes from an inequality of the form $x\le\alpha(\log(\eu+x))^\kappa+\beta$, which we now solve.

\begin{lemma}\label{lem:calculus}
Let $\alpha>0$, $\beta\ge0$ and $\kappa\ge1$, and let $x\ge0$ satisfy $x\le\alpha(\log(\eu+x))^\kappa+\beta$. Then $x\le\max\{2\beta,\,2\alpha(2\log(2\alpha+\eu)+2\kappa\log2\kappa)^{\kappa}\}$.
\end{lemma}

\begin{proof}
If $x\le2\beta$ we are done. Otherwise $x\le\alpha'(\log(\eu+x))^\kappa$ with $\alpha'=2\alpha$. We put $s=\log(\eu+x)\ge1$. Then $\eu^s=\eu+x\le\eu+\alpha's^\kappa\le(\eu+\alpha')s^\kappa$, so $s\le\log(\eu+\alpha')+\kappa\log s$. By concavity, we have $\log s\le\log(2\kappa)+\frac{s}{2\kappa}-1$, hence $\kappa\log s\le\kappa\log2\kappa+\frac s2$, and therefore $s\le2\log(\eu+\alpha')+2\kappa\log2\kappa$. Finally $x\le\alpha's^\kappa$.
\end{proof}

\begin{proof}[Proof of Theorem~\ref{thm:B}]
Let $P\in R$. For $v\in S$ we put
\[
I_v=\bigl\{i:\ \lambda_{D_i,v}(P)>\nu\Lambda_v(P)+c_v\bigr\}.
\]
If $|I_v|\ge g$, any $I\subseteq I_v$ with $|I|=g$ contradicts \ref{D1}. Hence $|I_v|\le g-1$ for every $v\in S$, and $\bigl|\bigcup_{v\in S}I_v\bigr|\le(g-1)|S|<n$. We choose $i_0\notin\bigcup_{v\in S}I_v$. Then $\lambda_{D_{i_0},v}(P)\le\nu\Lambda_v(P)+c_v$ for $v\in S$. For $v\notin S$, by \ref{D4} and integrality, we have $\lambda_{D_{i_0},v}(P)\le\lambda_{D,v}(P)+\delta_v\le\gamma_v+\delta_v$. Summing with the weights $n_v$ and using \ref{D3} and \ref{D2}, we have
\[
a\hh(P)-b\le h_{D_{i_0}}(P)\le\nu\sum_{v\in S}n_vC_v\bigl(\log(\eu+\hh(P))\bigr)^{\kappa}+\sum_{v\in S}n_vc_v+\sum_{v\notin S}n_v(\gamma_v+\delta_v).
\]
Dividing by $a$, we have $\hh(P)\le\alpha(\log(\eu+\hh(P)))^\kappa+\beta$. If $\alpha=0$ then $\hh(P)\le\beta$. Otherwise Lemma~\ref{lem:calculus} applies.
\end{proof}

\begin{remark}\label{rem:mixed}
If \ref{D2} holds with an exponent $\kappa_\infty$ at the archimedean places of $S$ and $\kappa_{\rm f}$ at the finite places, the same argument implies $\hh(P)\le\alpha_\infty L^{\kappa_\infty}+\alpha_{\rm f}L^{\kappa_{\rm f}}+\beta$ with $L=\log(\eu+\hh(P))$, where $\alpha_\infty$ and $\alpha_{\rm f}$ are defined as $\alpha$ with the sum restricted to the archimedean and to the finite places of $S$. The largest of the three terms is at least $\hh(P)/3$, so $\hh(P)\le3\beta$ or $\hh(P)$ is at most the bound of Lemma~\ref{lem:calculus} for $(3\alpha_\ast,0,\kappa_\ast)$ with $\ast\in\{\infty,{\rm f}\}$. Proposition~\ref{prop:baker} allows any $\kappa_\infty>1$ and $\kappa_{\rm f}=\kappa$.
\end{remark}

\begin{proof}[Proof of Theorem~\ref{thm:A}]
We take the data listed above, with $C_v=\max\{0,\max_{y\in Y}C_{y,v}\}$ and the exponent $\kappa$ of Proposition~\ref{prop:baker}. Only the $C_v$ depend on the basis $P_1,\dots,P_r$. With $\gamma_v=\gamma_v(R)$ we have $\sum_{v\notin S}n_v(\gamma_v+\delta_v)=\gamma(R)+\sum_{v\notin S}n_v\delta_v$, so the numbers $\alpha$ and $\beta$ of Theorem~\ref{thm:B} are those of Theorem~\ref{thm:A}, and Theorem~\ref{thm:B} implies the bound.
\end{proof}

\begin{proof}[Proof of Corollary~\ref{cor:elliptic}]
We apply Theorem~\ref{thm:A} with $g=1$, $n=1$ and $D_1=D$, so that $g_0=1$ and $\kappa=r+3$. The hypothesis on intersections holds because $\Supp D$ is finite, and $n=1>0=(g-1)|S|$. For archimedean $S$, we use the second part of Proposition~\ref{prop:baker}. If $D$ is reduced, then in Proposition~\ref{prop:loj} the scheme $Z=D$ is reduced, so $\mathcal J=\mathcal I$ and $\nu=1$.
\end{proof}

If the $D_i$ are only defined over a finite extension $K'$ of $K$, the proof applies to $A(K)$ with the condition $n>(g-1)|S'|$, where $S'$ is the set of places above $S$.

The main obstacle to a fully explicit bound is the $C_v$, which come from Theorems~\ref{thm:PW} and~\ref{thm:gaudron}. For $K=\QQ$ and $S=\{\infty\}$, only archimedean bounds are needed, and they are explicit for Jacobians of genus two curves \cite{Vog06} and powers of an elliptic curve \cite{Da95}.

\section{Abelian surfaces}\label{sec:surfaces}

\begin{proof}[Proof of Corollary~\ref{cor:surface}]
Two effective divisors on a surface have finite intersection if and only if they have no common irreducible component, so Theorem~\ref{thm:A} applies with $g=2$. If $A$ is geometrically simple, then $g_0=2$ and $\kappa=1+(2r+3)/2=r+5/2$. Otherwise $g_0=1$ and $\kappa=2r+4$. If every place of $S$ is archimedean, the $C_v$ may be taken from the second part of Proposition~\ref{prop:baker}, with any $\kappa>1$.
\end{proof}

\begin{proof}[Proof of Corollary~\ref{cor:jacobian}]
The curve $W$ is irreducible and ample, and it defines the principal polarisation of $J$. If $W+R=W$, then $R$ lies in the kernel of the polarisation $J\to\widehat J$, $x\mapsto t_x^*\cO(W)\otimes\cO(W)^{-1}$, which is trivial. Hence $R=0$. Thus the translates $W+R_i$ are distinct irreducible curves, and Corollary~\ref{cor:surface} applies. For $K=\QQ$ and $S=\{\infty\}$ we have $|S|=1<2$, and any $\kappa>1$ is allowed.
\end{proof}

As in Corollary~\ref{cor:tropes}, let $C/K$ be a curve of genus two with a $K$-rational Weierstrass point $w_1$, and let $w_1,\dots,w_6$ be its Weierstrass points over $\Kbar$. Since the canonical pencil is the pullback of $\cO_{\mathbb P^1}(1)$ by the quotient by $\iota$, the divisor $P+\iota P$ is canonical for every $P$, and in particular $2w_a$ is canonical. The divisor $\Theta=\{[P-w_1]:P\in C\}$ is symmetric, since $-[P-w_1]=[w_1-P]=[\iota P-w_1]$.

The sixteen points of $J[2]$ are the classes $[w_a-w_b]$ with $1\le a,b\le6$, and $\Theta\cap J[2]=\{[w_a-w_1]:1\le a\le6\}$ has six elements \cite{CF96}. Since $x\in\Theta+T$ if and only if $x-T\in\Theta$, every point of $J[2]$ lies on exactly six of the sixteen divisors $\Theta+T$, $T\in J[2]$.

In the proof of the following proposition we use that on a curve of genus two, two linearly equivalent effective divisors of degree two are either equal or both canonical. Indeed, by Riemann--Roch \cite[Ch.~IV, \S1]{Har77} an effective divisor $E$ of degree two satisfies $h^0(E)=1$ unless $E$ is canonical, in which case $h^0(E)=2$.

\begin{proposition}\label{prop:tropes}
For distinct $T,T'\in J[2]$, the divisors $\Theta+T$ and $\Theta+T'$ meet transversally in exactly two points, and both lie in $J[2]$.
\end{proposition}

\begin{proof}
Translating by $T$ we may assume $T=0$, and we write $T'=[w_a-w_b]$ with $a\ne b$. A point $[P-w_1]=[Q-w_1]+[w_a-w_b]$ of $\Theta\cap(\Theta+T')$ satisfies $P+w_b\sim Q+w_a$. If these divisors are equal, then $P=w_a$ and $Q=w_b$, and the point is $[w_a-w_1]$. Otherwise both are canonical, so $P=\iota w_b=w_b$ and $Q=w_a$, and the point is $[w_b-w_1]$. These two points are distinct and lie in $J[2]$. Since $\Theta\cdot(\Theta+T')=\Theta^2=2$, each has intersection multiplicity one.
\end{proof}

\begin{proof}[Proof of Corollary~\ref{cor:tropes}]
The divisors $\Theta+T_i$ are defined over $K$, since $w_1$ and the $T_i$ are $K$-rational. They are irreducible and ample, and they are pairwise distinct by the argument in the proof of Corollary~\ref{cor:jacobian}, so no two of them have a common component and Corollary~\ref{cor:surface} applies. By Proposition~\ref{prop:tropes}, any two of them meet transversally in two points of $J[2]$. Hence the set $Y$ of Section~\ref{sec:runge} is contained in $J[2]$, so each $C_v$ only bounds the proximity to $2$-torsion points. Moreover each intersection is reduced, so $\nu=1$ in \ref{D1} by the remark after Proposition~\ref{prop:loj}. The fact that every point of $J[2]$ lies on six of the sixteen divisors is used only in the comparison with Runge's method after Corollary~\ref{cor:tropes}.
\end{proof}

In Corollary~\ref{cor:tropes}, replacing $P$ by $2P$ turns the transcendence input into lower bounds for linear forms $\sum_kn_ku_k-\omega$ in the logarithms of a Mordell--Weil basis and the periods, the analogue of the linear forms in elliptic logarithms of Bosser and Surroca.

\section{Subvarieties}\label{sec:sub}

\begin{proof}[Proof of Theorem~\ref{thm:sub}]
Let $Y\subset X(\Kbar)$ be the union of the supports of all intersections of $m$ of the $D_i$. It is finite by hypothesis. The data \ref{D1}--\ref{D4} exist with $X$ in place of $A$ and, in \ref{D1}, sets $I$ with $|I|=m$. Indeed, Proposition~\ref{prop:loj} holds on any projective variety, and Lemma~\ref{lem:ample} implies \ref{D3}, while \ref{D4} holds as in Section~\ref{sec:runge}. For \ref{D2}, the reduced point $\{y\}$ of $X$, $y\in Y$, is the pullback of the reduced point $\{y\}$ of $A$, so by Theorem~\ref{thm:weil}(f) its Weil functions on $X$ are those on $A$ up to $O(1)$, and Proposition~\ref{prop:baker} applies since $X(K)\subseteq A(K)$ and $P\ne y$. In the proof of Theorem~\ref{thm:B}, at most $m-1$ indices are excluded at each place of $S$, and since $n>(m-1)|S|$, some $D_{i_0}$ stays away from $P$ at every place of $S$. The rest of the proof is unchanged, and for archimedean $S$ we use the second part of Proposition~\ref{prop:baker}.
\end{proof}

\begin{proof}[Proof of Corollary~\ref{cor:quadratic}]
Since $C$ is not hyperelliptic, every effective divisor $E$ of degree two on $C$ satisfies $\dim|E|=0$. Hence $\psi$ is injective, and its differential at $E$, whose kernel has dimension $\dim|E|$ \cite[Ch.~IV, \S1]{ACGH}, is injective. So $\psi$ is a closed immersion, and we identify $C^{(2)}$ with the surface $X=\psi(C^{(2)})\subset J$. Let $\pi:C\times C\to C^{(2)}$ be the quotient map, of degree two, and $p_1,p_2$ the projections. Then $\pi^*\Delta_z=p_1^*z+p_2^*z$, both components having multiplicity one since $\pi$ is \'etale outside the diagonal, so $2\,\Delta_z^2=(\pi^*\Delta_z)^2=2$ and $\Delta_z^2=1$.

Let $\Gamma\subset C^{(2)}$ be an irreducible curve. The support of $\pi^*\Gamma$ is invariant under the exchange of the factors, so it is not contained in a union of fibres of $p_1$, and hence $\pi^*\Gamma\cdot p_1^*z>0$. Thus $2\,\Gamma\cdot \Delta_z=\pi^*\Gamma\cdot\pi^*\Delta_z>0$, and $\Delta_z$ is ample by the Nakai--Moishezon criterion.

For $i\ne j$ we have $\Delta_{z_i}\cap \Delta_{z_j}=\{z_i+z_j\}$, and since the curves $\Delta_z$ are algebraically equivalent, we have $\Delta_{z_i}\cdot \Delta_{z_j}=\Delta_z^2=1$, so the intersection is transversal. Three distinct $\Delta_{z_i}$ have no common point. Theorem~\ref{thm:sub} applies with $m=2$ and $Y=\{z_i+z_j:i<j\}$, and $\nu=1$ by transversality.
\end{proof}

\medskip
\noindent\textbf{Acknowledgements.} The author was supported by Oakland University and its BFA grant in this research, and thanks  Anthropic's Claude for useful conversations, which helped search the literature, check examples and proofread and polish the text. The author takes full responsibility for the content of the manuscript.

\end{document}